\documentclass[10pt, english]{amsart}

\usepackage{amsmath,amssymb,enumerate}

\usepackage[T1]{fontenc}
\usepackage[all]{xy}

\usepackage{babel}
\usepackage{amstext}
\usepackage{amsmath}
\usepackage{amsfonts}
\usepackage{latexsym}
\usepackage{ifthen}

\usepackage{xypic}
\xyoption{all}
\newcommand{\E}{{\mathcal E}}

\newcommand{\sJ}{{\mathcal J}}

\newtheorem{lemma1}{}[section]

\newenvironment{lemma}{\begin{lemma1}{\bf Lemma.}}{\end{lemma1}}
\newenvironment{example}{\begin{lemma1}{\bf Example.}\rm}{\end{lemma1}}

\newenvironment{theorem}{\begin{lemma1}{\bf Theorem.}}{\end{lemma1}}
\newenvironment{proposition}{\begin{lemma1}{\bf Proposition.}}{\end{lemma1}}
\newenvironment{corollary}{\begin{lemma1}{\bf Corollary.}}{\end{lemma1}}
\newenvironment{remark}{\begin{lemma1}{\bf Remark.}\rm}{\end{lemma1}}

\newenvironment{definition}{\begin{lemma1}{\bf Definition.}}{\end{lemma1}}

\newenvironment{problem}{\begin{lemma1}{\bf Problem.}}{\end{lemma1}}

\newenvironment{remark*}{{\bf Remark.}}{}
\newenvironment{example*}{{\bf Example.}}{}
\newenvironment{assumption*}{{\bf Assumption.}}{}

\newcommand{\PP}{\ensuremath{\mathbb{P}}}

\makeatletter
\ifnum\@ptsize=0  \fi \ifnum\@ptsize=2  \fi 

\newcommand\sA{{\mathcal A}}

\newcommand\sE{{\mathcal E}}

\newcommand\sF{{\mathcal F}}

\newcommand\sH{{\mathcal H}}
\newcommand\sI{{\mathcal I}}

\newcommand\sL{{\mathcal L}}

\newcommand\sO{{\mathcal O}}

\title{Some Remarks on the 6-dimensional sphere} 
\date{\today}

\author{Thomas Peternell}

\address{Thomas Peternell, Mathematisches Institut, Universit\"at Bayreuth, 95440 Bayreuth, 
Germany}

\email{thomas.peternell@uni-bayreuth.de}

\begin{document}

\maketitle

\begin{abstract} Given a smooth complex structure $X$  of algebraic dimension $0$ on the $6$-sphere $S^6$, we study various geometric aspects of $X$. We show that $X$ cannot be covered by a compact family 
of curves, hence does not admit any meromorphic dominant map to a surface. In case $X$ does not carry any curve, either the tangent bundle or some quotient of rank $2$ has a Hermite-Einstein
metric. We study further the algebraic dimension of the projectivized tangent bundle $\PP(T_X)$ as well as the geometry of surfaces in $X$. Finally, we construct new manifolds out of $X$ 
(in the hope that they might lead to a contradiction to the existence of $X$).
\end{abstract}

\tableofcontents

\section{Introduction} It is a longstanding conjecture that the $6-$dimensional sphere does not carry a complex structure. There are some results supporting this conjecture.
Assume such a complex structure $X$ exists. 
The papers \cite{CDP98} and \cite{CDP20} claim that the algebraic dimension $a(X) = 0$, so $X$ cannot carry any non-constant meromorphic function. Recently, we were informed by N. Honda and J.Viaclovsky that Lemma 3.2 
in \cite{CDP98} is not correct, since it misses the case of non-trivial monodromy. The effect is that there might be a complex structure $X$ on $S^6$ of algebraic dimension $a(X) = 1$ with a fibration $f: X \to \PP_1$ 
whose general fiber is a torus of algebraic dimension $0$. And in fact, subsequently Levent Alpöge \cite{Al26} posted a paper constructing such a fibration, using AI; see also Philipp Engel \cite{Eng26} 
Recently, Honda-Viaclovsky \cite{HV24} have shown that there is no surjective holomorphic map from $X$ not only to a projective but to any compact complex surface. 
The paper \cite{HKP00}  says that, provided $a(X) = 0$, then $X$ can have at most 
two independent holomorphic vector fields.
For further information, we
refer to \cite{ABGKR18} and to \cite{An18} for a computation of potential Hodge numbers.

This paper is concerned with potential complex structures $X$ on $S^6$ with algebraic dimension $a(X) = 0$. 
We first extend the previous results and show that $X$ cannot carry a {\it compact} positive-dimensional family of curves. In other words, all irreducible components of positive dimension of the cycle space of 1-cycles
must be non-compact. In case of rational curves, this non-compactness phenomenon however cannot occur. 

All the papers discussed above assume some additional structure on $X$ and then derive a contradiction. We now turn the perspective around:  we assume that $X$ does not carry any compact complex curve.
It will not play any role whether $X$ contains some irreducible surfaces or not; anyway there can be only finitely many of them and they are all homologous to $0$. 

We will show that then either the tangent bundle $T_X$ is stable for
all Gauduchon metrics $g$, and hence $g$-Hermite-Einstein or the maximal destabilizing subsheaf $\sF$ is a reflexive non locally free sheaves of rank $2$ which is $g$-stable for all $g$ and hence has an Hermite-Einstein 
property. 

Often it is useful to study a manifold $X$ via the projectivised tangent bundle $\mathbb P(T_X)$. In our context, we show that the algebraic dimension can be at most $2$ and actually vanishes, if $X$ does not carry any curve. 
It is interesting to note that $\mathbb P(T_X)$ is diffeomorphic to the $5$-dimensional quadric $Q_5 \subset \PP_6$. 

Since $a(X) = 0$, $X$ contains at most finitely many irreducible divisiors, i.e., irreducible reduced surfaces $S \subset X$. We show that if $S $ is normal, then $S$ is actually smooth, and in fact a torus, a hyperelliptic surface,
a Kodaira surface, a Hopf surface or an Inoue surface in the notation of \cite{BHPV04}. It seems more difficult to gets hands on potential non-normal surfaces; we present some partial results.

 If $S \subset X$ is a smooth surface, then, given any positive integer
$m$,  we find a line bundle $\sL$ such that $\sL^{\otimes m} \simeq \sO_X(S)$. This defines a cyclic cover
$$f_m: Y_m \to X$$
of degree $m$. The manifold $Y_m$ has the following Chern numbers: $c_1(Y_m) = 0; \ c_2(Y_m) = 0$ and $c_3(Y_m) = 2m$. Therefore $b_2(Y_m)$ gets arbitrarily leading to a potentially  interesting problem 
on threefolds with $c_1 = 0$ and $c_2 = 0$.

As usual and without further mentioning, $T_X$ will denote the tangent bundle of a complex manifold $X$, and $\Omega_X = \Omega^1_X$ is the sheaf of holomorphic $1$-forms.  The algebraic dimension of $X$,
i.e., the transcendence degree of the field of meromorphic functions over $\mathbb C$,  
is denoted by $a(X)$. 

{\it Throughout the paper, $X$ is always assumed to be a  smooth compact complex threefold homeomorphic to $S^6$ with algebraic dimension $0$; so there is no non-constant meromorphic map on $X$. 
 }
 
 I would like to thank the referee for very valuable comments. 

\section{Families of curves} 

\begin{theorem} \label{thm:curves}  $X$ does not admit a compact family of generically irreducible curves covering $X$.
\end{theorem} 

In other words, let $T $ be a compact irreducible subspace of the cycle space such that the general $t \in T$ corresponds to an irreducible curve. Let $\mathcal U \to T$ be the graph of the family with projection
$p: \mathcal U \to X$. Then $p(\mathcal U) \neq X$, i.e., $\dim p(\mathcal U) = 2$.

\begin{proof}  Assume to the contrary that  $\mathcal U \to T$ is such a family with $p(\mathcal U) = X$. 


{\it Case 1.} $\dim T = 2$.  By \cite{HV24}, we may assume that $p$ is generically finite of degree $d \geq 2$. 

In fact, if  $ d = 1$ and $p$ is biholomorphic, then we conclude by \cite{HV24}. Thus we may assume that $p$ is properly bimeromorphic. Then $p$ must contract an irreducible divisor $D$ which projects onto $T$.
However $D$ is clearly algebraic and so is $T$. Thus $a(X) = a({\mathcal C}) \geq a(T) = 2$, a contradiction. 

So $d \geq 2$. 
Let $t_0 \in T$ be general. Then through a general point of $C_{t_0}$ we find $d$ curves of type $C_t$. Now we take the closure of the union of these curves to obtain a 
divisor containing $C_{t_0}$. But there are only finitely many divisors in $X$, since $a(X) = 0$. Note that the closure is indeed a surface; in fact, $D$ is an irreducible component of the analytic set 
$$ p\big(q^{-1}q (p^{-1}(C_{t_0}))\bigr).$$

{\it Case 2.} $\dim T = 3$.  In this case we consider the divisor swept out by curves $C_t$ through a general point 
 $x \in X$ and conclude as above.
 
 {\it Case 3.} $\dim T = 2m$ with $m \geq 2$. Choose $x_1, \ldots x_m \in X$ general and set 
 $$ \tilde T = \{ t \in T  \vert x_1, \ldots, x_m \in C_t\}.$$ 
 Then $\dim \tilde T = 2$ and we argue as in Case 1, replacing $T$ by $\tilde T$. 
 
 {\it Case 4.} $\dim T = 2m+1$. Choose $\tilde T$ as in Case 3 and pick another point $y \in X$ general. 
 Then argue as in Case 2.

\end{proof} 

\begin{corollary}   $X$ does not admit a non-constant meromorphic map to a compact curve or a  compact surface, possibly singular. 
\end{corollary} 

In case of a non-compact family we can say at least the following. 

\begin{theorem} \label{thm:ratcurves}  $X$ does not admit any family of generically irreducible rational  curves covering an open subset $U$ of $X$. 
\end{theorem} 

\begin{proof}  Let $C_t$ be a general member of the family. Then $T_X \vert C_t$ is nef. This is a standard argument which we will recall for the convenience of the reader. Given this, we conclude as follows.
Let $\tau: \PP_1 \to C_t$ be the normalization. Then $\tau^*(T_X)$ is nef with $c_1(\tau^*(T_X)) = 0$, hence trivial. But $\tau^*(T_X)$ contains $T_{\PP_1}$, a contradiction. 

To check the nefness, let $p: \mathcal C \to U$ be the normalized graph of the family. Let $q: \mathcal C \to T$ be the projection to the parameter space; so the general fiber $F$ of $q$ is a smooth 
rational curve and $\mathcal C$ is smooth around this fiber. Thus we obtain an inclusion
$$ T_{\mathcal C} \vert F \subset p^*(T_X \vert C_t)$$ 
which is generically an isomorphism. Thus it suffices to show the nefness of $ T_{\mathcal C} \vert F $. 
But this follows from the tangent sequence
$$ 0 \to T_{\mathcal C / T} \vert F = T_F \to  T_{\mathcal C} \vert F \to q^*(T_T) \vert F = \sO_F^{\oplus 2} \to 0.$$
\end{proof} 

\begin{remark} {\rm The same argument works also in the elliptic case provided that the morphism $T_{\mathcal C} \to p^*(T_X)$ is not an isomorphism on $F$ which means that 
$p$ is not \'etale in a neighborhood of $F$ }
\end{remark}

\section{Stability}

Recall that a metric $g$ on a compact complex manifold $Y$ of dimension $n$ is called {\it Gauduchon}, if $$\partial \overline{\partial } (\omega^{n-1}) = 0$$
for the associated $(1,1)$-form $\omega$. 
By a theorem of Gauduchon \cite{Ga84}, Gauduchon metrics exist on any compact complex manifold. A torsion free sheaf $\sF$ of rank $r$ is $g-$stable if
$$  \mu_g(\sE) :=  \frac {c_1(\E) \cdot \omega^{n-1}}{s}  < \frac{c_1(\sF)\cdot \omega^{n-1}}{r} =: \mu_g(\sF).$$ 
for all proper subsheaves $\sE \subset \sF$, where $s$  denotes the rank of $\sE$. 
Here we have to regard the Chern class $c_1$ as elements in the Bott-Chern cohomology
$$H^{1,1}_{\rm BC}(X,\mathbb R) = \{\psi \in \sA^{1,1}(X); d \psi = 0\} / \partial \overline{\partial} \sA^{0,0}(X) 
 $$
simply because $\omega^{n-1}$ is not closed in our context. 
Here $\sA^{p,q}(X)$ denotes the space of smooth forms of type $(p,q)$. 


Back to our threefold $X$,  we  first recall the following result from\cite[10.4]{HKP00}.

\begin{lemma} \label{lem1} 
Assume that $X$ does not contain any compact complex curve. 
Then 
$$ H^0(X,\Omega_X \otimes \sL) = 0$$
for all line bundles $\sL$ on $X$. 
\end{lemma} 

\begin{proof} Assume 
$H^0(X,\Omega_X \otimes \sL) \ne 0$ and take
$$ 0 \ne s \in H^0(X,\Omega_X \otimes \sL).$$
Substituting $\sL$ by $\sL \otimes \sO_X(-D)$ with a suitable effective divisor $D$, we may assume that the zero locus of $s$ has dimension at most one. 
Since $X$ does not contain any compact curve, the zero locus of $s$ is finite (or empty). Hence
$$ c_3(\Omega_X \otimes \sL) \geq 0.$$
Since $ c_3(\Omega_X \otimes \sL) = c_3(\Omega_X)$, this contradicts $$c_3(\Omega_X ) = -c_3(X) = \chi_{\rm top}(X) = -2.$$
\end{proof} 

\begin{remark} {\rm In general, if $X$ possibly contains curves, we have a least the bound 
$$ h^0(X,\Omega_X) \leq 1,$$
see \cite[10.3]{HKP00}. 
These arguments show actually the following. 

Assume that $H^0(X, K_X \otimes \sL^{\otimes 3}) = 0$.
Then $h^0(X,\Omega_X \otimes \sL) \leq 1$
(which is a priori clear for general $\sL$ by semicontinuity).}
\end{remark} 

In the following, the assumption on the non-existence of curves is only used to be able to deduce that $H^0(X,\Omega_X \otimes \sL) = 0$ for all line bundles $\sL$. 
\begin{proposition}  \label{prop2}
\begin{enumerate}
\item Assume that $X$ does not contain any compact complex curve.
Let $\sL$ be any line bundle on $X$. Then 
$$ h^0(X,T_X \otimes \sL) \leq 1.$$
\item  Suppose  that $$H^0(X,T_X \otimes \sL) \ne 0$$ for some line bundle $\sL$. Then $\sL$ is unique provided that $\sL^* \subset T_X$ is saturated which is equivalent to saying that 
sections in $T_X \otimes \sL$ do not vanish in codimension one.
\end{enumerate}
\end{proposition} 

\begin{proof}
(a) Assume $ h^0(X,T_X \otimes \sL) \geq 2$ and take two linearly independent sections $s_1, s_2 \in H^0(X, T_X \otimes \sL)$. Since $a(X) = 0$, the subsheaf in $T_X$ 
generated by $s_1 $ and $s_2$ must have rank $2$. This contradicts Proposition \ref{prop1}.  

(b)  Suppose  there is another line bundle $\tilde \sL$ such that $H^0(X,T_X \otimes \tilde \sL) \ne 0$
and such that $\tilde \sL \subset T_X$ is saturated. Then the induced map 
$$ \sL^* \oplus \tilde \sL^* \to T_X$$
has rank two. Thus we obtain a non-zero map
$$ \sL^* \otimes \tilde \sL^* \to \bigwedge^2 T_X = \Omega^1_X \otimes \omega^{-1}_X. $$
This contradicts Lemma \ref{lem1}. 
\end{proof} 

In general, we only have the bound $h^0(X,T_X \otimes \sL) \leq 3$, since $a(X) = 0$. Although $h^0(X,T_X) \leq 2$ by \cite{HKP00}, there might be some line bundle $\sL$
such that $h^0(X,T_X \otimes \sL) = 3$.

\begin{proposition} \label{prop1} 
Assume that $X$ does not contain any compact complex curve.
Let $\sE \subset T_X$ be a  subsheaf of rank at most $2$. Then $\sE $ has rank one, so is locally free. 

If $\sE$ is further saturated in $T_X$, then 
$ \sF := T_X /\sE$ is reflexive, not locally free,  with $c_3(\sF) = 2$. 
Dualizing, we obtain an exact sequence 
$$ 0 \to \sF^* \to \Omega_X \to \sI_A \otimes \sL^* \to 0$$
with a finite set $A$ of length $2$.

\end{proposition} 

\begin{proof} Assume first that $\sE$ has rank $2$. Then $ (T_X / \sE)^*$ is  reflexive of rank $1$, hence a locally free subsheaf of $\Omega_X$
of rank one. This contradicts Lemma \ref{lem1}. 

Assuming $\sE$ to be saturated,  $\sE =: \sL$ is locally free of rank $1$. Let $\sF = T_X /\sL$, a torsion free sheaf of rank $2$. Let $x$ be a singular point of $\sF$ and $U$ a ball around $x$. 
Since $$H^0(U,T_X) \to H^0(U \setminus \{x\}, T_X) $$ is surjective and since $H^1(U \setminus \{x\},\sL) = 0$, the morphism
$$ H^0(U,\sF) \to H^0(U \setminus \{x\},\sF)$$
is surjective. Hence $\sF$ is reflexive. 
Since $c_3(X) = 2$, we conclude that $c_3(\sF) = 2$, hence $\sF$ is not locally free.
Dualizing, we obtain an exact sequence 
$$ 0 \to \sF^* \to \Omega_X \to \sI_A \otimes \sL^* \to 0$$
with a finite set $A$.
Then $$ -2 = c_3(\Omega_X) = c_3(\sF^*) + c_3(\sI_A).$$
Since $\sF^* \simeq \sF \otimes \det(\sF)$, $c_3(\sF^*) = c_3(\sF)$. Moreover
$c_3(\sI_A) $ is twice the length of $A$ (e.g., by Riemann-Roch).
Hence $A$ has length $2$.
\end{proof}

\begin{theorem}  \label{thm:stable}
 Assume that $X$ does not contain any compact complex curve. Fix a Gauduchon metric $g$ on $X$. 
Then  exactly one the following holds. 
\begin{enumerate}
\item  $T_X$ is $g$-stable. 
\item There exists a reflexive non locally free $g$-stable sheaf $\sF \subset \Omega_X$ of rank $2$ with $c_3(\sF) = 2$, coming with exact sequences
$$ 0 \to \sL \to T_X \to \sF \to 0 $$
and
$$ 0 \to \sF^* \to \Omega_X \to \sI_A \otimes \sL^* \to 0 $$
where $\sL$ is a line bundle on $X$ with $\mu_g(\sL) \geq \mu_g(T_X)$  and $A$ is a finite set of length $2$. 
\end{enumerate} 
\end{theorem}

\begin{proof} We assume that $T_X $ is not $g-$stable and show item (b). 
By assumption, there exists a destabilizing saturated subsheaf
$$ \sE \subset T_X. $$
By Proposition \ref{prop1}, $\sE$ is reflexive of rank one, hence locally free. 
Then we apply again Proposition \ref{prop1} and observe that $\sF^*$ 
 must be $g$-stable, otherwise we obtain a rank one subsheaf $\sA \subset \sF^* \subset \Omega_X$ which contradicts Lemma \ref{lem1}.
Thus $\sF$ is $g$-stable as well. 

\end{proof} 

In other words, the line bundle $\sL$ in Part (b) of Theorem \ref{thm:stable} is maximal destabilizing w.r.t. $g$. For the existence of maximal destabilizing
subsheaves in the Gauduchon context we refer to \cite{Br01}, \cite{Br03}.


\begin{corollary}  Assume that $X$ does not contain any compact complex curve.
Then exactly one of the following holds. 
\begin{enumerate}
\item  $T_X$ is $g$-stable for some Gauduchon metrics $g$ on $X$. Consequently,  there exists a metric $h = h(g)$ on $T_X$ such that $(T_X,h)$ is Hermite-Einstein w.r.t. $g$. 
\item For any Gauduchon metric $g$, the tangent bundle $T_X$ is not $g$-stable. 
 Let $\sL_g \subset T_X$ be the (maximal) destabilizing rank one subsheaf with torsion free quotient $\sF$ according to Theorem \ref{thm:stable}.  Then  $\sL_g$ is independent of $g$ and so is $\sF_g$. 
 Further, 
$\sF$ is  reflexive and $g$-stable for all Gauduchon metrics $g$. Hence by \cite{CZ25} there exists a metric $h(g)$  on $\sF \vert X^{\circ} $ such that $(\sF, h(g))$  is $g$-Hermite-Einstein.
Here $X^{\circ}$ is the locally free locus of $\sF$ (i.e. $X^{\circ}$ is obtained from $X$ by taking out a set of length $2$). 
\end{enumerate}
\end{corollary} 

Unfortunately, it seems completely unclear how to use the Hermite-Einstein property in our context.

\begin{example}  For the previous considerations, the non-existence of sections in $\Omega_X \otimes \sL$ was crucial. What can be said about possible sections in the presence of curves? 
(1) Consider  $\omega \in H^0(X,\Omega_X \otimes \sL)$ be non-zero. Let $C \subset X$ be a smooth curve of genus $g$ such that 
$\omega \vert C = 0 $ of order exactly $k$  so that 
$$ \omega \in H^0(X,\sI^k_C \otimes \Omega_X \otimes \sL)$$
and $k$ is maximal with this property in the sense that there is no ideal sheaf $\mathcal J $ properly contained in  $\sI_C^k$ such that 
$$  \omega \in H^0(X,\sJ \otimes \Omega_X \otimes \sL).$$
We thus assume in particular that $\omega$ does not vanish along any other curve. 
We claim that $g = g(C) = 2$. To see this, let
$$ \pi: \hat X \to X$$ 
be the blow-up of $C$ and let $E$ be the exceptional divisor. 
Then 
$$ \pi^*(\omega) \in H^0(\hat X, \pi^*(\Omega_X \otimes \sL) \otimes \sO_{\hat X}(-kE)) $$
and as a section of this bundle, $\pi^*(\omega)$ vanishes nowhere; otherwise $\omega$ would have a larger zero locus. Hence
$$ c_3( \pi^*(\Omega_X \otimes \sL)) \otimes \sO_{\hat X}(-kE)) = 0.$$
Now 
$$  c_3( \pi^*(\Omega_X \otimes \sL) \otimes \sO_{\hat X}(-E)) = c_3(\pi^*(\Omega_X) ) - k^3 E^3 = -2 + k^3 c_1(N^*_{C/X}).$$
Hence 
$$  -2 - k^3 (2-2g) = 0,$$
and therefore $g = 2$ (and $k = 1$). 

(2) Given a non-zero form $\omega \in H^0(X,\Omega_X \otimes \sL)$ without any further requirement, assume that $\pi: \hat X\to X$ is a bimeromorphic map from a compact manifold $\hat X$ such that 
$\pi^*(\omega) \in H^0(\hat X, \pi^*(\Omega_X \otimes \sL) \otimes \sI_E)$ has no further zeroes and $E$ is a divisor with simple normal crossings. Then 
$$ c_3(\pi^*(\Omega_X \otimes \sL) \otimes \sI_E) = 0,$$ which yields 
$$ E^3 = 2.$$

\end{example} 

\begin{remark} {\rm Without the assumption on the non-existence of curves, we can say the following. Suppose that $T_X$ is not $g-$stable for some Gauduchon metric $g$. Let $\sE \subset T_X$ be 
destabilizing.

Suppose first that $\sE$ has rank $1$. Then statement (b) in Theorem \ref{thm:stable} remains true with the exception that  $A$ might have components if dimension $1$ and $\sF$ might not be $g$-stable. In that case we have an exact sequence 
$$ 0 \to \sL_1 \to \sF \to \sJ_B \otimes \sL_2 \to 0$$
with line bundles $\sL_j$ and $\dim B \leq 1$. 

If $\sE$ had rank $2$, then either $\sE$ is $g-$stable or there is a sequence 
$$ 0 \to \sL_1 \to \sE \to \sJ_B \otimes \sL_2 \to 0$$
with $\dim B \leq 1$.

Notice that we never used the slopes in the definition of stability, but just the existence of subsheaves of $T_X$ in the unstable case. 
In fact, if $\sL$ is a line bundle on $X$, then $c_1(L) \cdot \omega^2 \geq 0 $ for all $g$ if and only if $\sL$ is pseudo-effective, i.e.,
carries a singular metric with positive curvature current, see  \cite{Ya19} and \cite{CP25}, appendix.

}
\end{remark} 
\begin{remark}  \label{tosatti} {\rm 
 In the paper \cite{To15}, Tosatti developped the theory of non K\"ahler Calabi-Yau manifolds $X$ in the sense that the first Bott-Chern class vanishes. 
This however does not apply in our situation: 
 the Bott-Chern class 
$ c_1^{BC}(X) $
does not vanish. 
In fact, there is an exact sequence 
$$ 0 = H^1(X,\mathbb R/\mathbb Z) \to {\rm Pic}(X) \to H^{1,1}_{BC}(X,\mathbb R) ,$$
see proof of Theorem 1.4.(b) in \cite{To15}  and Example 3.5 ibid.
Actually $\dim H^{1,1}_{BC}(X,\mathbb C) = 2h^1(X,\sO_X)$, see \cite[0.1]{An18}. Hence 
the morphism $${\rm Pic}(X) \to H^{1,1}_{BC}(X,\mathbb R)$$ is an isomorphism. 
}

\end{remark}

\section{The algebraic dimension of the projectivized tangent bundle}

In this section we analyze the algebraic dimension $a(\PP(T_X))$.

\begin{theorem}  \label{prop:A}  Assume that $X$ does not contain any compact complex curve.
Then $$ a(\PP(T_X)) = 0.$$
\end{theorem} 

\begin{proof}  Set $\PP = \PP(T_X) $ with projection $\pi: \PP \to X$ and assume that $a(\PP) \geq 1$. Then we obtain a non-constant meromorphic map 
$$ \varphi: \PP \dasharrow Z = \PP_1.$$ Let $\sigma: \hat \PP \to \PP$ be a sequence of blow-ups such that the induced map $\hat \varphi: \Hat \PP \to Z$ is 
holomorphic. Let 
$$\sL = ( \sigma_* \hat \varphi^*(\sO_Z(1)))^{**}.$$
Denoting $\zeta = \sO_{\PP}(1)$, we have 
$$ \sL = \zeta^m \otimes \pi^*(M)$$
with a line bundle $M$ on $X$ and some positive integer $m$. 
We claim that $m = 1$. In fact, if $m \geq 2$, then $\sL$ is divisible by $m$ in ${\rm Pic}(\PP)$, since $M$ is divisible in ${\rm Pic}(X) \simeq H^1(X,\sO_X)$. 
Write $\sL = \sH^m$ with a line bundle $\sH$. Then 
$$ \sigma^*(\sH^m) = \hat \varphi^*(\sO_Z(1)) \otimes \sO_{\hat \PP}(\sum a_j E_j)$$
where $E_j$ are the exceptional components for $\sigma$ and $a_j \in \mathbb Z$. 
Since $\hat \varphi^*(\sO_Z(1))$ and the $E_j$ generate ${\rm Pic}(\hat \PP)$ numerically, we may write  
$$ \sigma^*(\sH) \equiv \hat \varphi^*(\sO_Z(\mu)) \otimes \sO_{\hat \PP}(\sum b_j E_j)$$
as $\mathbb Q$-divisors. Thus
$$ \hat \varphi^*(\sO_Z(m\mu-1)) \equiv \sO_{\hat \PP}(\sum ((mb_j - a_j)E_j)$$
which is clearly impossible unless $m = \mu = 1$.
So 
$$ \sL = \zeta \otimes \pi^*(M)$$ 
and therefore
$$ 2 \leq h^0(\PP, \zeta \otimes \pi^*(M)) = h^0(X, T_X \otimes M).$$
This contradicts Proposition \ref{prop2}. 

\end{proof} 

\begin{corollary}  Assume that $X$ does not contain any compact complex curve.
Then $$h^0(X,S^m T_X \otimes \sL) \leq 1$$ for all positive integers $m$ and all line bundles $\sL$ on $X$. 
\end{corollary} 

\begin{proof} 
In fact,  $H^0(X,S^m T_X \otimes \sL) \simeq H^0(\PP(T_X), \zeta^m \otimes \pi^*(\sL)).$ Since $a(\PP(T_X)) = 0$, we conclude. 
\end{proof} 

\begin{remark} {\rm The assumption on the non-existence of curves is only used to have $h^0(X,T_X \otimes \sL) \leq 1$.}
\end{remark}

\begin{remark}  {\rm  Assume that $X$ does not contain any compact complex curve.
Then $$H^0(X, S^m\Omega_X \otimes \sL) = 0 $$ 
for all line bundles $\sL$. In fact, let $\omega \subset  H^0(X, S^m\Omega_X \otimes \sL)$ be a non-zero section. Then there exists an effective divisor $D$, possibly zero, such that $\omega$ has at most finitely many zeroes, regarded as 
section in $S^m\Omega_X \otimes \sL \otimes \sO_X(-D)$. Here we use the assumption that $X$ does not contain any curve.
But $$c_3(S^m\Omega_X \otimes \sL \otimes \sO_X(-D)) < 0.$$ 

 In particular, 
 $$ a(\PP(\Omega_X)) = 0.$$
}
\end{remark}

We now turn to the case when $X$ may contain curves. 

\begin{theorem} \label{prop:B} Without any assumption on curves in $X$, the following holds. 
\begin{enumerate} 
\item 
$ a(\PP(T_X)) \leq 2.$ 
\item If $ a(\PP(T_X)) = 1$, then there exists a line bundle $M$ on $X$ such that $$h^0(X,T_X \otimes M) = 2,$$
and the sections generate a subsheaf of $T_X \otimes M$ of rank $2$. 
\item  If $ a(\PP(T_X)) = 2$, then there exists a line bundle $M$ on $X$ such that $$h^0(X,T_X \otimes M) = 3,$$ and
$T_X \otimes M$ is generically generated. 
\end{enumerate} 
\end{theorem} 

\begin{proof} 
(a) This is a special case of \cite[Thm.3.8]{Ue75}.

(b)  Next assume $a(\PP(T_X)) = 1$. Then $Z = \PP_1$, and there is a line bundle $M$ on $X$ such that $h^0(X,T_X \otimes M) \geq 2$. It remains to exclude that 
$h^0(X,T_X \otimes M) = 3$. In this case $T_X \otimes M$ is generically spanned by three sections. But these sections yield two algebraically independent meromorphic functions 
on $\PP(T_X)$.

(c) Finally, suppose that  $ a(\PP(T_X)) = 2$. 
Let 
$$\varphi: \PP(T_X) \dasharrow Z$$ be the algebraic reduction, so that $a(\PP(T_X)) = \dim Z = 2$. 
Then $\dim \varphi (F_{\pi}) \geq 1$ for the fibers $F_{\pi}$ of $\pi$; otherwise we had a dominant meromorphic map $X \dasharrow Z$
contradicting $a(X) = 0$. Hence $Z$ is uniruled. Since $X$ is simply connected (resp. does not carry a closed holomorphic one-form), $Z$ must be rational. 
Hence we may assume
$Z = \PP_2$. 
Now the same arguments as in the proof of Theorem \ref{prop:A} yield a line bundle $M$ on $X$ such that 
$ h^0(X,T_X \otimes M) \geq 3$. Since $a(X) = 0$, the sections of $T_X \otimes M$ must span $T_X \otimes M$ generically and  $h^0(X,T_X \otimes M) = 3$.

\end{proof} 


\begin{remark} {\rm Theorem \ref{prop:B} holds also for $\Omega_X$ instead of $T_X$. }
\end{remark} 

\begin{remark} {\rm  The manifolds $\PP(T_X)$ and $\PP(\Omega_X)$ are diffeomorphic but not biholomorphic; see \cite{Hi05}, 
It is further known that $\PP(T_X)$ and $\PP(\Omega_X)$ are diffeomorphic to the $5$-dimensional quadric $Q \subset \PP_6$, \cite[Prop.8]{KT20}.
So we might ask whether a non-algebraic structure on $Q$ can have algebraic dimension $0$. }
\end{remark} 

\section{The structure of potential divisors}

Throughout this section, $S \subset X$ denotes an irreducible reduced surface and we are aiming to discuss the structure of $S$.  Let $\omega_S$ be the dualizing sheaf of $S$.
First we collect some obvious general statements. 

\begin{proposition} \label{prop0}
\begin{enumerate}
\item $S$ is a Gorenstein surface with $\chi(S,\sO_S) = 0$.
\item $c_1(\omega_S) = 0$ in $H^2(S,\mathbb Z)$, we will write shortly $\omega_S \equiv 0$.
\end{enumerate} 
\end{proposition}

\begin{theorem}
If $S$ is smooth, then $S$ is a torus, a hyperelliptic surface, a Kodaira surface, a Hopf surface or an Inoue surface.
\end{theorem} 

\begin{proof} This follows from classification, having in mind that a surface $S$ of type VII with $c_2(S) = 0$ must be a Hopf surface or an
Inoue surface, see \cite[sect. 18]{BHPV04} and \cite{Te94}. 

\end{proof} 

\begin{theorem}  \label{thm:normal} If $S$ is normal, then $S$ must be smooth.
\end{theorem} 

\begin{proof} Assume to the contrary that $S$ is singular. Let 
$$\sigma: \hat S \to S$$
be a minimal desingularization. 

{\it Case 1.} Suppose that $S$ has only ADE singularities. Then $\omega_{\hat S} \equiv 0$, in particular $\hat S$ is minimal and contains a 
$(-2)$-curve. Recall that $\kappa (\hat S) \leq 0$. So if $\hat S$ is not K\"ahler, then $\hat S$ cannot be a Kodaira surface, hence must be of Type VII with curves.
Since $b_2(\hat S) = - c_1(\omega_{\hat S})^2 $, it follows that $b_2(\hat S) = 0$. Then either argue by the Leray spectral sequence to obtain a contradiction, or observe that 
$\hat S$ must be a Hopf surface \cite{BHPV04}, but Hopf surfaces do not contain $(-2)$-curves. 

If $\hat S$ is K\"ahler, then $\kappa (\hat S) = 0$. Since $\hat S$ contains $(-2)$-curves, $\hat S$ must be a K3 surface or an Enriques surface. But then $\chi(\sO_{\hat S}) = \chi(\sO_S) \ne 0$,
contradicting Proposition \ref{prop0}.

{\it Case 2.} Thus $S$ must have some singularity $x_0$ which is not an ADE singularity. Thus  $x_0$ is an irrational singularity and 
\begin{equation} \label {eqC} \chi(\sO_{\hat S}) = \chi(\sO_S) - \chi(R^1\sigma_*(\sO_{\hat S})) < 0.\end{equation}
Thus $\hat S$ must be K\"ahler.  Since
$$ \omega_{\hat S} = \sigma^*(\omega_S) \otimes \sI_E$$
with a non-zero effective divisor $E$ supported in the exceptional locus of $\sigma$, $\kappa (\hat S) = -\infty$. 
Suppose first that $\omega_S \simeq \sO_S$. By \cite{Um81} (it suffices to assume that $S$ is Moishezon),  we have $H^1(\sO_S) = 0$, 
a contradiction. So $\omega_S$ is torsion. 
Write $q := h^1(\sO_{\hat S}) \geq 1$. 
Then $\hat S \to C$ is a possibly blown up $\mathbb P_1$-bundle over a 
curve $C$ of genus $q$. Thus 
$$ \chi(\sO_{\hat S}) = 1 - q.$$ 
However, $\sigma$ must contract a curve of genus at least $q$, hence $h^0(R^1\sigma_*(\sO_{\hat S}) \geq q$, so that $\chi(\sO_{\hat S}) \leq - q$ by
Equation (\ref{eqC}). One can also use the sequence
$$ 0 \to H^1(\sO_S) \to H^1(\sO_{\hat S}) \to H^0(R^1\sigma_*(\sO_{\hat S}) \to H^2(\sO_S) = 0.$$

\end{proof}  

\begin{corollary} Assume that $X$ does not contain any curve. Let $S \subset X$ be an irreducible surface. Then $S$ is smooth; more precisely, a torus of algebraic dimension $0$
or an Inoue surface. 
\end{corollary} 

\begin{proof} Suppose $S$ is singular. 
 By Theorem \ref{thm:normal}, $S$ is non-normal. But since $S$ is Gorenstein, the non-normal locus is of pure dimension one. 
 For the last statement, observe that Kodaira surfaces, hyperelliptic surface, tori of positive algebraic dimension  and Hopf surfaces contain curves. 
 \end{proof}
 
 \begin{remark} {\rm  It is much more difficult to study non-normal surfaces $S\subset X$. Let $N \subset S$ be the non-normal locus, equipped with the structure given by the conductor ideal. Let 
 $$ \tilde S \to S$$ be the normalization and denote by 
$ \tilde N$ the complex-analytic preimage of $N$. The dualizing sheaves of $S$ and $\tilde S$ are related by the following formula
$$ \omega_{\tilde S} \simeq \sI_{\tilde N} \otimes \eta^*(\omega_S),$$
where $\sI_{\tilde N} $ denotes the ideal sheaf, see \cite[sect. 8]{Mo82}. It is easy to check that 
$$ \chi(\sO_{\tilde N}) = 0.$$ 
 Of course, $\tilde S$ need not be Gorenstein any more. Let $\sigma: \hat S \to \tilde S$ denote the minimal desingularization,
 so that  $\sigma_*(\omega_{\hat S}) \subset \omega_{\tilde S}$. If $\hat S$ is K\"ahler, then, having in mind that $\sigma^* \eta^*(\omega_S) \equiv 0$, the surface $\hat S$ is uniruled. 
 
Assume that $\tilde S$ is already smooth and that $\pi: \tilde S \to C$ is a ruled surface. Following \cite[V.2]{Ha77}, let $C_0 \in \tilde S$ denote a section with $C_0^2 =: -e $ minimal and
 let $F$ be a fiber of $\pi$. Then 
 $$ \tilde N \equiv 2C_0 + (e+2-2g) F.$$ 
 Thus either $\tilde N = C_1 + C_2 + \pi-{\rm fibers}$  with sections $C_j$ or $\tilde N = 2C_1 + \pi-{\rm fibers}$ with a section $C_1$. In the first case $C_1 $ and $C_2$ are glued and in the second case, $C_1$ is 
 "glued of order $2$". In the first case, we have to distinguish two cases, according to whether the gluing respects $\pi$ or not; cp. \cite{KW88}. This leads to the following subcases.
\begin{enumerate}
 \item  there is a morphism $f: S \to C'$ such that the general fiber of $f$ is a singular rational curve with one simple node (thus a cubic in $\PP_2$) and $C \to C' $ is the normalization;
 \item   there is a morphism $f: S \to C'$ such that the general fiber of $f$  is a pair of smooth rational curves meeting transversely in one point and $C \to C' $ has degree $2$.
 \end{enumerate} 
 
 In the second case we still have a morphism $f: S \to C'$ such that the general fiber of $f$ is a singular rational curve with one simple cusp (thus again a cubic in $\PP_2$) and $C \to C' $ is the normalization.
 We first treat Subcase (a) and the second case, simultaneously.  Let $\ell $ be a general fiber of $f$. Then we have an exact sequence
 $$ 0 \to N^*_{S/X} \vert \ell  \to N^*_{\ell /X} \to N^*_{\ell /S} \to 0.$$
 Pulling back to the normalization $\tau: \PP_1 \to \ell$, it follows that 
 $$  N^*_{\ell /X} = \sO_{\ell}  \oplus \sO_{\ell} .$$
 By deformation theory, $\ell $ in a family covering an open set in $X$. But this is not possible by Theorem \ref{thm:ratcurves}. 
 
 It remains to treat subcase (b). Consider a general fiber $F$ of $f$ and let $\ell$ be an irreducible component of $F$. Since $N^*_{F/S}$ is trivial, we conclude that $N^*_{\ell/S} = \sO_{\ell} \oplus \mathbb C_x$,
 where $\mathbb C_x$ is a sheaf supported on the singular locus of $F$ with one-dimensional stalk. Arguing as above, we now obtain
 $$ N^*_{\ell/X} = \sO_{\ell} \oplus \sO_{\ell}(1).$$ Hence
 $T_X \vert \ell = \sO_{\ell}(2) \oplus \sO_{\ell} \oplus \sO_{\ell}(-1)$ which is impossible.
 
 The same arguments actually work also for blown-up ruled surfaces. So in case $\tilde S$ is smooth and K\"ahler, the only open case is when 
  $\tilde S $ is the projective plane $\PP_2$. In this case, $\tilde N \in \vert \sO_{\PP_2}(3)\vert $. 

}
\end{remark} 

Recall  that any line bundle $\sL$ has a  Bott-Chern class 
$$ c_1^{BC}(\sL) \in H^{1,1}_{BC}(X,\mathbb R) := \{ d{\rm - closed  real }(1,1){\rm - forms} \} / \{ i  \partial \overline {\partial} f; f \in \mathcal C^{\infty}(X, \mathbb R\}.$$
This leads to the definition of pseudo-effectivity and nefness of $c_1^{BC}(\sL)$, actually of any $\alpha \in H^{1,1}_{BC}(X, \mathbb R)$:

\begin{definition} Let $\alpha \in  H^{1,1}_{BC}(X, \mathbb R)$.
\begin{itemize}
\item $\alpha$ is pseudo-effective if $\alpha$ contains a positive closed $(1,1)$-current.
\item $\alpha $ is nef if for all $\epsilon > 0$, there a smooth form $\alpha_{\epsilon}$ in $\alpha$ such that $\alpha_{\epsilon} \geq - \epsilon \omega$.
Here $\omega$ is any fixed positive $(1,1)$-form. 
\end{itemize} 
\end{definition}

If $\alpha = c_1^{BC}(\sL)$ for some line bundle $\sL$, then $\alpha $ is nef (pseudo-effective) if and only $\sL$ is nef (pseudo-effective). 
It is known that $\alpha$ is pseudo-effective if and only if
$$ \alpha \cdot \omega_g \geq 0$$
for all Gauduchon metrics $g$; see \cite{PU18},\cite{OV25},\cite{CP25}.

\begin{theorem}  Let $S \subset X$ be an irreducible surface 
such that some (or any) desingularization is K\"ahler. 
Then $c_1^{BC}(\sO_X(S))$ is nef; equivalently, $\sO_X(S)$ is nef. 
\end{theorem}

\begin{proof}

Set $\alpha = c_1^{BC}(\sO_X(S))$ which is a pseudo-effective class. By \cite[Thm 3]{Pa98}, it suffices to show that $\alpha \vert Z$ is pseudo-effective for any irreducible compact analytic set $Z \subset X$ of 
positive dimension $d$. The case $d = 3$ is our assumption. So let $d=1,2$ and take a desingularizaton $\pi: \hat Z \to Z$. If $d = 1$ or $Z = S$, then  $\hat Z$ is K\"ahler. Hence $\pi^*(\alpha)$ is the Chern class of a 
numerically trivial line bundle on $\hat Z$ and hence even nef. If $d = 2$ and $Z \ne S$, then either $Z \cap S = \emptyset $ or an effective curve, hence pseudo-effective. 
Thus $\alpha \vert Z $ is nef by \cite[Thm.1]{Pa98}. 

\end{proof} 

\begin{remark} {\it If $\hat Z$ is not K\"ahler, then $\alpha \vert Z$ might not be pseudo-effective. }
\end{remark}

 \section{Construction of new manifolds from $X$}
 
 In this section we discuss constructions of new manifolds out of  $X$. 
 
 \subsection{Twisted Vector Fields} 
 
In the first part we consider a non-zero section $v \in H^0(X,T_X \otimes \sL)$, where $\sL$ is a line bundle on $X$. We will assume that $v$ vanishes exactly at the points 
 $p_1$ and $p_2$ ($p_1 \ne p_2$). Since $c_3(X) = 2$, this is equivalent to saying that $v$ vanishes at most on a finite set and $v$ does not vanish at some point of order $2$.  If $X$ does not contain any curve, this will occur for any $v$ unless 
 the order $2$ vanishing happens.  A priori,
 $v$ may vanish on a divisor $D$, but then we substitute $\sL$ by $\sL \otimes \sO_X(-D)$. 
 
 Now the section $v$ induces an exact sequence
 $$ 0 \to \sO_X \to T_X \otimes \sL \to \sF \to 0$$
 with a torsion free sheaf $\sF$ of rank $2$. Since $c_2(\sF) = 2$, $\sF$ is not locally free. 
 Arguing as in the proof of Proposition \ref{prop1}, $\sF$ is actually reflexive.  
 Thus we obtain a $4$-dimensional irreducible hypersurface 
 $$ Y := \PP(\sF) \subset \PP(T_X)$$ 
 with a projection
$$ \mu: Y \to X,$$ which is a generically a $\PP_1$-bundle with two fibers $F_j$ over $p_j$ isomorphic to  $\PP_2$. 
 Cleary $Y$ is irreducible and smooth outside $F_1$ and $F_2$. 
Since $Y$ is Gorenstein, it fulfilles (S2) and (G1), hence is normal. However $Y$ cannot be smooth; otherwise the conormal sheaf $N^*_{F_j/Y}$ would be of the form $\sO \oplus \sO(-1)$, and then
$F_j$ would deform in $Y$ ($j = 1,2$).
Let 
$$ p: Z \to Y$$
be the graph of the family of "lines" in the fibers of $\mu$, with projection $q: Z \to T$.
Then $T$ is the blow-up of $X$ at $p_1$ and $p_2$; let $\tau: Z \to X$ denote the morphism and let $E_1$ and $E_2$ denote the exceptional divisors.
We obtain a diagram 
$$\begin{gathered} 
\xymatrix{ 
 Z \ar[r]^ p \ar[d]_{q} & Y \ar[d]^{\mu} \\
T \ar[r]_{\tau} & X.
}
\end{gathered}$$
Observe that  $Z = \PP(\hat {\sF})$, where $\hat {\sF} = \tau^*(\sF) / {\rm torsion}$.
The locally free sheaf $\sF$ sits in an exact sequence
$$ 0 \to \sO_T \to \tau^*(T_X) \to \hat \sF \to 0.$$
Note also that $T$ is homeomorphic to 
$\PP(\sO_{\PP_2} \oplus \sO_{\PP_2}(1))$, the blow up of $\mathbb P_3$ in one point. In particular, $Z \subset \PP(T_X($ is a smooth divisor, and
we easily compute 
$$ K_Z \simeq p^*(K_Y).$$
Thus, $Y$ has canonical singularities. As to the Betti numbers, 
$b_j(Z) = 0$ for $j$ odd and $b_2(Z) = b_6(Z) = 2$ and $b_4(Z) = 4$, hence $c_4(Z) = 12$.

\begin{proposition} Suppose that  $X$ does not contain any curve. Then
\begin{enumerate}
\item $H^0(X, \sF \otimes \sL) = 0$ for all line bundles $\sL$.
\item $a(Y) = a(Z) = 0$.
\end{enumerate} 
\end{proposition} 

\begin{proof} (a) Suppose that $h^0(X, \sF \otimes \sL) \ne 0 $ for some line bundle $\sL$. 
Since $\sF^* \subset \Omega_X \otimes \sL^*$ and since $\sF^* \simeq \sF \otimes \det \sF^*$, we obtain an inclusion
$$ \sF \otimes \sL \subset \Omega_X \otimes \det \sF,$$
hence $$ H^0(X,\Omega_X \otimes \det \sF) \ne 0.$$ 
This contradicts Lemma \ref{lem1}. 

(b) This follows from (a) by the same arguments as in the proof of Proposition \ref{prop:A}.
\end{proof} 

\begin{problem} Can a compact manifold $Z$ with the above constraints really exist?
\end{problem}

\subsection{A Covering Construction}





Let  $D$ be a smooth irreducible divisor on $X$. Choose a positive integer $m$ and  line bundle $\sL$ on $X$ such that 
$$ \sL^{\otimes m} = \sO_X(D). $$
This is possible since ${\rm Pic}(X) = H^1(X,\sO_X)$. Let 
$$f_m: Y_m \to X$$
be the associated cyclic covering of degree $m$. Since $D$ is smooth, so is $Y_m$.  Let $ D_m = f_m^{-1}(D)$; hence $f_m:  D_m \to D$ is biholomorphic. 
Observe next that $$K_{Y_m} = f_m^*(K_X \otimes \sL^{\otimes (m-1)}),$$ so that $c_1(Y_m) = c_1(K_{Y_m}) = 0$. From the tangent sequence
$$ 0 \to T_{Y_m} \to f_m^*(T_X) \to N_{ D_m/Y_m} \to 0$$
we deduce the following Chern class equation on $Y$: 
$$ 0 =  c_2(f_m^*(T_X)) = c_2(Y_m) + c_1(Y_m) \cdot c_1(N_{D_m/Y_m}) + c_2(N_{D_m/Y_m}) = c_2(Y_m).$$
Using again the tangent sequence, we therefore get
$ c_3(f_m^*(T_X))  = c_3(Y_m)$, hence
$$ c_3(Y_m) =  2m.$$  
Consequently, $$ b_2(Y_m) \geq m-1.$$ Note also that $a(Y_m) = 0$. 

In summary, we constructed -  provided $S^6$ has a smooth complex structure and carries a smooth divisior - for any positive integer $m$  a $3$-dimensional compact complex manifold $Y $ such that $c_1(Y) = 0$, $c_2(Y) = 0$ and 
$c_3(Y) = 2m$. In particular, $c_3(Y) $ gets arbitrarily large, and so does $b_2(Y)$.

If $Y$ is K\"ahler, this is not possible. In fact, there is a finite \'etale cover $\tilde Y \to Y$ with $\tilde Y$ a torus. Hence $b_2(Y) \leq b_2(\tilde Y ) = 15$. 
This boundedness remains true if $Y$ is merely bimeromorphic to a K\"ahler manifold, \cite[3.10]{BCDG25}. Thus we ask the following general

\begin{problem} Let $X$ be a $3-$dimensional compact complex manifold with $c_1(X) = 0$ and $c_2(X) = 0$ (in $H^*(X,\mathbb R)$). Which values can the Betti numbers 
take? Can $b_2(X) $ be arbitrarily large? 
\end{problem} 

One might also strengthen the assumptions in the problem by additionally requiring that $a(X) = 0$. 

In the following we recall some examples of threefolds (not in class $\mathcal C$) with $c_1(X) = 0$ and $c_2(X) = 0$. All these however have $b_2 = 0$. 

\begin{example} Let $X_k := k\#(S^3 \times S^3)$ be the $k$-fold connected sum of $S^3 \times S^3$. 
Observe that $b_1(X_k) = b_2(X_k)= 0$ and $b_3(X_k) = 2k$ and that 
$X_k$ admits a complex structure \cite{LT93}. In particular, $c_1(X_k) = c_2(X_k) = 0$. 
If $k = 1$, then $X_1$ can be realized by a Calabi-Eckmann threefold which has $a(X_1) = 2$. It can be deformed to obtain $a = 1$, see 
Example 2.3 in \cite{CDP98} and  \cite[sect.18]{Ue75}. It seems unknown whether $a(X_1) = 0$ can happen.
\end{example} 

\begin{example} Certain Hopf threefolds provide complex structures $X$ on $S^1 \times S^5$ with $a(X) = 0 = b_2(X) =b_3(X)$, but $b_1(X) = 1$. 
So again $c_1(X) = c_2(X) = 0$. See Example 2.4 in \cite{CDP98} and \cite[sect.18]{Ue75}.
\end{example} 

\begin{example}  Following Example 2.5 in \cite{CDP98}, let $\Gamma \subset SL(2,\mathbb C)$ be a torsion free cocompact lattice such that 
$$ X = SL(2,\mathbb C)/\Gamma$$
has $b_1(X) = 0$. Then one checks that $b_2(X) = 0$ and $b_3(X) = 2$. Further $a(X) = 0$. Since $X$ is homogeneous, $X$ does not contain any divisor. 

\end{example} 

As a final remark, the most difficult case seems when $X$ does not carry any geometric object: no divisors, no curves, more generally, no positive closed $(p,p)$-currents ($p=1,2)$
no subsheaves in $T_X$ nor in $\Omega_X$.









\end{document}